\documentclass[11pt,letterpaper,reqno]{amsart}
\usepackage[T1]{fontenc}
\usepackage{amsmath,amssymb,mathpazo,microtype}
\usepackage[letterpaper,margin=1in]{geometry}
\usepackage[colorlinks=true,linkcolor=blue,citecolor=blue,urlcolor=blue]{hyperref}
\newtheorem{theorem}{Theorem}[section]
\newtheorem*{mainrestatement}{Theorem~\ref{thm:first-grigorchuk}}
\newtheorem{lemma}[theorem]{Lemma}
\newtheorem{proposition}[theorem]{Proposition}
\theoremstyle{definition}
\newtheorem{definition}[theorem]{Definition}

\newtheorem{question}[theorem]{Question}

\newtheorem{corollary}[theorem]{Corollary}

\usepackage{setspace}

\newcommand{\D}{\mathcal D}

\newcommand{\dist}{\operatorname{dist}}
\title[The large-scale geometry of the first Grigorchuk group]{On the decomposition complexity of the first Grigorchuk group}
\author{Jintao Deng,\quad Geng Tian}
\date{}
\begin{document}
\onehalfspacing	
	
\begin{abstract}
For an finitely generated, infinite group, we establish an obstruction to the finite symmetric decomposition complexity if it is quasi-isometric to its Cartesian square with the $\ell^1$-metric.

As an application, we show that the first Grigorchuk group does not have the finite decomposition complexity.
\end{abstract}
\maketitle
\tableofcontents

\section{Introduction}
To study the topological rigidity of smooth manifolds, Guentner, Tessera and Yu  \cite{gty12} introduced the concept of finite decomposition complexity (FDC) for the fundamental groups of the manifolds. It is a coarse invariant and a generalization of the concept of finite asymptotic dimension and hence it implies Yu's property A (cf.~\cite{ny}). For discrete metric spaces with bounded geometry, Guentner--Tessera--Yu \cite{gty} showed the following implications 
$$
 \text{finite asymptotic dimension} \Longrightarrow
 \text{FDC} \Longrightarrow \text{Yu's property A}.
$$

In the area of geometric group theory, the first Grigorchuk group plays crucial roles in its development. It is a finitely generated group introduced by Grigorchuk in 1980 \cite{burnside} to answer a question of Burnside. The group acts on the rooted binary tree and has intermediate growth, with word balls growing faster than every polynomial and more slowly than every exponential of positive rate. Thus it is amenable and lies outside the class of elementary amenable groups \cite{grig,branch}. Guentner, Tessera and Yu asked whether every countable amenable group has FDC, in particular about the first Grigorchuk group in \cite{gty10} and \cite{gty}. Nowak--Yu \cite[Open Question~2.9.3, p.~46]{ny}, Chen--Zhang \cite{cz} and Yu \cite{yu19} also asked the following open question.

\begin{question}
Does the first Grigorchuk group have finite decomposition complexity?
\end{question}

The first Grigorchuk group $G$ is amenable, thus has Yu's property A. And, Smith showed that the asymptotic dimension of $G$ is infinite using the commensurability of $G$ with $G\times G$ to construct coarse embeddings of $\mathbb Z^n$ into $G$ for every $n$ (cf.~ \cite{smith}). It remains open whether the first Grigorchuk grou has FDC. In this paper, we give a negative answer to this question.

\newcommand{\mainTheoremStatement}{%
Let $H$ be an infinite, finitely generated group equippedd with the word length metric associated with a finite symmetric generatng subset. If $H$ is quasi-isometric to its Cartesian square $H\times H$ equipped with the $\ell^1$-metric, then $H$ does not have finite decomposition complexity.
\par
In particular, let $G$ be the first Grigorchuk group $G$ does not have finite decomposition complexity.}

\begin{theorem}\label{thm:first-grigorchuk}
\mainTheoremStatement
\end{theorem}

As pointed out by the example of the wreath product $\mathbb Z\wr\mathbb Z$, infinite asymptotic dimension is compatible with FDC (see \cite[Example~2.5]{gty12}). Therefore, our result separates property A from FDC even among finitely generated amenable groups.

Our proof is inspired by the cutting-and-pasting argument of Guentner--Tessera--Yu \cite{gty12}. We first obtan $G\simeq G\times G$ from commensurability. Using this quasi-isometry, we propagate a support estimate for cocycles through successive decompositions. If $G$ had FDC, this estimate would force the constant function $1$ on its Cayley graph to vanish, and this is a contradiction.

We would like to emphasize that this criterion requires that the considered group is finitely generated. 

Our criterion can also be used to study the hyperbolic dimension introduced by Buyalo and Schroeder \cite{bs}and the \emph{weak hyperbolic dimension} \cite{cappadocia} introduced by Cappadocia. Both dimensions are invariant under quasi-isometries, but may change under a coarse equivalence. For every metric space $X$, these dimensions satisfy the following inequalities 
$$
  {\rm w\mbox{-}hyperdim}(X) \leq {\rm hyperdim}(X) \leq {\rm asdim}(X).
$$
Since $\mathbb Z^n$ has hyperbolic dimension zero for every $n$, Smith's embeddings leave both dimensions undetermined for $G$. Nicas and Rosenthal asked whether the first Grigorchuk group has finite weak hyperbolic dimension \cite{nr}. We answer the question by the following. 

\begin{corollary}
The first Grigorchuk group has infinite weak hyperbolic dimension, and hence infinite hyperbolic dimension.
\end{corollary}

The paper is organized as follows. In Section~\ref{prelim}, we describe the first Grigorchuk group through its action on the rooted binary tree and recall the concept of finite decomposition complexity. In Section~\ref{mechanism}, we introduce cubical cochains on Cartesian powers of a Cayley graph and establish the obstruction to the FDC. In Section~\ref{sec:main-proof}, we prove that the first Grigorchuk group is quasi-isometric to its Cartesian square and the main Theorem~\ref{thm:first-grigorchuk}. In Section \ref{remarks}, we give another application of our method of the Cartesian product to the hyperbolic dimension.\\

\emph{\bf Acknowledgments.} We wold like to thank Prof. Guoliang Yu for inspiring conversations on this topic. \\

\emph{\bf AI disclosure.} The ChatGPT-6 Astra for assistance in understanding the structure of first Grigorchuk group and the concept of hyperbolic dimension, and for language editing during the preparation of this manuscript.  All the main ideas, and proof strategies in this article originated from the authors.

\section{Preliminaries}\label{prelim}

\subsection{The first Grigorchuk group}\label{sec:first-grigorchuk} Burnside asked whether every finitely generated group in which every element has finite order must be finite. Grigorchuk constructed his example in his 1980 paper \emph{Burnside's problem on periodic groups} \cite{burnside}. In this model, the elements of the infinite, finitely generated torsion group are measure-preserving transformations of the unit interval, identified when they agree almost everywhere with respect to Lebesgue measure. One generator exchanges the two halves, and the other three exchange halves of selected dyadic subintervals.

In \cite{grig}, he further identified this example as the member $G_{(012)^\infty}$ of a family of groups and proved that it has intermediate growth \cite{grig}, and thus it is an amenable group. 

The first Grigorchuk group can also be defined as subgroup of automorphism group on a binary tree. The definition used in this paper is taken from \cite[\S1.6.1]{branch}.

\begin{definition}[{\cite{branch}}]\label{def:first-grigorchuk}
Let $T$ be the rooted binary tree whose vertices are the finite words $\{0,1\}^*$.
The root is the empty word $\varepsilon$, and the children of $w$ are $w0$ and $w1$.
The automorphisms $a,b,c,d$ fix $\varepsilon$ and act on every nonempty word by the following rules, where $w$ is any finite suffix.
\[
\begin{array}{c|cc}
 s & s(0w) & s(1w)\\ \hline
 a & 1w    & 0w\\
 b & 0a(w) & 1c(w)\\
 c & 0a(w) & 1d(w)\\
 d & 0w    & 1b(w)
\end{array}
\]
The \emph{first Grigorchuk group} is $G=\langle a,b,c,d\rangle\subseteq \operatorname{Aut}(T)$.
\end{definition}
We equip $G$ with the word metric $d_S$ associated with the finite symmetric generating subset $S=\{a^{\pm1},b^{\pm1},c^{\pm1},d^{\pm1}\}$.

\subsection{Some concepts in coarse geometry}
Throughout the paper, we equip each finitely generated group $H$ with the word metric associated with a finite symmetric generating subset $S=S^{-1}$. Let $|h|_S$ be the least length of an $S$-word representing $h$,and define the left invariant metric by $d_S(x,y)=|x^{-1}y|_S$ for all $x,y\in H$.

The Cayley graph has vertex set $H$ and undirected edges $\{x,xs\}$ for $x\in H$ and $s\in S\setminus\{1\}$. Its path metric on vertices is $d_S$. 

A map $f:X\to Y$ is a \emph{quasi-isometry} if there are $\lambda\geq 1$, $C\geq 0$ such that
$$\lambda^{-1}d_X(x,x')-C\leq d_Y(fx,fx')\leq\lambda d_X(x,x')+C,$$
and $Y=N_C(f(X))$, where $N_C(W)=\{y:\dist(y,W)\le C\}$ is the closed $C$-neighborhood.

\subsection{Finite decomposition complexity}\label{sec:fdc}
We follow Guentner--Tessera--Yu \cite[Definitions~2.1--2.3]{gty12}.
A \emph{metric family} is a countable family of metric spaces.
We identify a metric space $X$ with the singleton family $\{X\}$.

A metric family $\mathcal X$ is \emph{bounded} if $\sup_{X\in\mathcal X}\operatorname{diam}(X)<\infty$.
It has \emph{uniformly bounded geometry} if for every $R>0$ there is a
constant $C_R<\infty$ such that $|B_X(x,R)|\le C_R$ for all
$X\in\mathcal X$ and $x\in X$.

Let $t>0$. A family $(U_j)_{j\in J}$ of subspaces of $X$ is
\emph{$t$-disjoint} if
$$
 d_X(U_j,U_k)=\inf\{d_X(x,y):x\in U_j,\ y\in U_k\}\ge t
 \qquad (j\ne k).
$$
A metric family $\mathcal X$ is \emph{$t$-decomposable over} a metric family $\mathcal{Y}$, written $\mathcal X\xrightarrow{t}\mathcal Y$,
if every $X\in\mathcal X$ admits a decomposition
$$
 X=X_0\cup X_1,\qquad X_i=\bigsqcup_{j\in J_i}X_{ij}\quad(i=0,1),
$$
where each $X_{ij}$, with the induced metric, belongs to $\mathcal Y$.
For each fixed $i$, the family $(X_{ij})_{j\in J_i}$ must be
$t$-disjoint. 

A metric family $\mathcal X$ is \emph{decomposable over} a collection
$\mathfrak A$ of metric families if for every $t>0$ there exists
$\mathcal Y_t\in\mathfrak A$ such that $\mathcal X\xrightarrow{t}\mathcal Y_t$.
The collection $\mathfrak A$ is \emph{stable under decomposition} if it
contains every metric family decomposable over $\mathfrak A$.

\begin{definition}[{\cite{gty}}]\label{def:fdc}
Let $\D$ be the smallest collection of metric families that contains
all bounded metric families and is stable under decomposition.
A metric family $\mathcal X$ has \emph{finite decomposition complexity}
(FDC) if $\mathcal X\in\D$. In particular, a metric space $X$ is said to have FDC if $\{X\}\in\D$.
\end{definition}

For the transfinite induction in Section~\ref{mechanism}, we use the terminolodgies in \cite{gty}. Let $\D_0$ be the collection of bounded metric families. For each ordinal $\alpha>0$, let $\D_\alpha$ consist of the metric families decomposable over $\bigcup_{\beta<\alpha}\D_\beta$. More precisely,
$$
 \D_\alpha=\bigl\{\mathcal X:
 \text{for every }t>0\text{ there exist }\beta<\alpha
 \text{ and }\mathcal Y\in\D_\beta
 \text{ with }\mathcal X\xrightarrow{t}\mathcal Y\bigr\}.
$$

We say that $\mathcal X$ is \emph{at level $\alpha$} if $\mathcal X\in\D_\alpha$.
Guentner--Tessera--Yu \cite{gty} showed that
$$
 \mathcal X\text{ has FDC}\Longleftrightarrow
 \mathcal X\in\D_\alpha\text{ for some countable ordinal }\alpha.
$$

\section{Groups quasi-isometric to their Cartesian square}\label{mechanism}
\markboth{\MakeUppercase{\shortauthors}}{\MakeUppercase{Groups quasi-isometric to their Cartesian square}}

In this section, we shall recall some notions from graph theory and establish the obstruction to the finite decomposition complexity. 

For two metric spaces $(X_1,d_1)$ and $(X_2,d_2)$, we consider the $\ell^1$-metric on $X_1\times X_2$ by
$$
d\big((x_1,x_2),(x'_1,x'_2)\big)=d_1(x_1,x'_1)+d_2(x_2,x'_2),
$$
for all $(x_1,x_2),(x'_1,x'_2)\in X_1\times X_2$.

The following is the main theorem in this section, and it establishes the obstrution to the FDC.
\begin{theorem}\label{thm}
Let $H$ be an infinite, finitely generated group with the left-invariant proper word metric $d$ associated with a finite symmetric generating subset. If $H$ is quasi-isometric to $H\times H$, then $H$ does not have finite decomposition complexity.
\end{theorem}

The proof of the this result is inspired by the controlled
Mayer--Vietoris argument of Guentner--Tessera--Yu \cite{gty12}. More precisely, we split the constant $0$-cocycle $1$ on the Cayley graph of $H$Along every decompostion. The finite decomposition complexity of $H$  would force $1$ to vanish.

\subsection{Cubical cochains and support}\label{sec:cubical-cochains}

In this subsection, we recall some notations in algebraic topology \cite{hatcher}.

Let $X_r=\Gamma^r$ for $r\ge1$, where $\Gamma$ is the Cayley graph of $H$.
Regard each edge of $\Gamma$ as a unit interval and equip the vertex set
$X_r^{(0)}$ with the $\ell^1$-metric. In $X_r$, a closed $m$-cell is of the product 
$$\sigma=C_1\times\cdots\times C_r$$ 
with $m$ edge factors and $r-m$ vertex factors. For $m \geq 1$, the distance between two vertices of $\sigma$ is the
number of coordinates in which they differ. Thus, the vertex diameter of such a $\sigma$ is $m$.

A cellular $q$-chain is a finite sum 
$$\sum_{\sigma}\sigma, $$
where each $\sigma$ is a $q$-cell. Its boundary $\partial\sigma$ is the sum of the codimension-one faces of $\sigma$. The set of all $q$-chains on $X_r$ isdenoted as $C_q(X_r)$.

In the following, we consider cochains on $X_r$ with coefficients in $\mathbb Z_2=\mathbb Z/2\mathbb Z$. A cellular $q$-cochain is a map 
$$c:C_q(X_r)\to \mathbb{Z}_2.$$
The set of all $q$-cochains on $X_r$ is denoted as $C^q(X_r)$.
The \emph{coboundary} of a $q$-cochain is the $(q+1)$-cochain defined by
$$
(dc)(\sigma)=c(\partial\sigma)=\sum_{\tau\prec\sigma}c(\tau),
$$
where $\sigma$ is a $(q+1)$-cell, and $\tau\prec\sigma$ ranges over the codimension-one faces
(cf.~\cite[\S3.1, pp.~202--203]{hatcher}). In the sum of $\partial^2\sigma$, every codimension-two face occurs twice and cancels, so $\partial^2=0$ and
$d^2=0$.

A \emph{$q$-cocycle} is a $q$-cochain $\omega$ satisfying $d\omega=0$. For a
vertex function $h$, we have $(dh)([x,y])=h(x)+h(y)$, so a $0$-cocycle
is constant on each connected component. In degree $q\ge1$, a
\emph{primitive} of $\omega$ is a $(q-1)$-cochain $u$ with $du=\omega$.

Let $\sigma^{(0)}$ be the vertices of a cell $\sigma$. The \emph{vertex
support} of $c$ is defined as 
$$
 \operatorname{v-supp}(c)=
 \bigcup_{\substack{\sigma:\ \text{a }q\text{-cell of }X_r\\ c(\sigma)\ne0}}
 \sigma^{(0)}.
$$
For $Z\subseteq X_r^{(0)}$, let $N_R(Z)$ be the closed $R$-neighborhood of $Z$ in the vertex metric. Taking the
coboundary enlarges vertex support by at most one step. Indeed, if
$(dc)(\sigma)\ne0$, then $c(\tau)\ne0$ for some face $\tau\prec\sigma$.
Every vertex of $\sigma$ lies on $\tau$ or is adjacent to a vertex
of $\tau$, and thus the vertex support of $dc$ is enlarged by one step. 

For example, let $h$ be the $0$-cochain with value $1$ at a single vertex $v$ of $\Gamma$ and $0$
elsewhere. Its coboundary $\omega=dh$ is $1$ precisely on the edges
incident to $v$, so $\omega$ is supported within distance $1$ of
$\{v\}$. Both $h$ and $h+1$ are primitives of $\omega$. Their vertex
supports are $\{v\}$ and $\Gamma^{(0)}\setminus\{v\}$, respectively.

\subsection{Proof of Theorem \ref{thm}}

In the rest of the section, we focus on the proof of Theorem \ref{thm}. This is done via analyzing the $\operatorname{v-support}$ of cochians as follows.\\

\noindent \textbf{Step~1:} Let $R\geq 0$, and let $Z$ be a uniformly bounded family of subspaces. A $q$-cocycle $\omega$ supported in $N_R(Z)$ vanishes for $q=0$ and, for $0<q<r$, has a primitive supported in $N_S(Z)$ with $S$ independent of $Z$ and $\omega$ (Proposition~\ref{s3:bounded}).\\

\noindent \textbf{Step~2:} For $q+1<r$, we split $\omega$ along the decomposition of $Z$. The induction hypothesis guarantees a controlled primitive for each overlap cocycle of Lemma~\ref{s3:overlap}, and the estimate passes from the decomposition of $Z$ (Proposition~\ref{s3:room}).\\

\noindent \textbf{Step~3:} When $r=q+1$ with $q>0$, we use the square quasi-isometry and Lemma~\ref{s3:transfer} to transfer $\omega$ to a cocylce on $X_{q+2}$. Step~2 gives a primitive on $X^{q+2}$, and its corrected pullback is a primitive near $Z$. \\

\noindent \textbf{Step~4:} We show that the degree-zero estimate would apply to $Z=X_1^{(0)}$ under assumption that $H$ has the FDC. In the case when $R=0$, it would force the constant $0$-cocycle $1$ to vanish, and this proves Theorem~\ref{thm}.

\subsection{The support estimate and the bounded case}
Given a cocycle supported on $N_R(Z)\subseteq X_r^{(0)}$, it is natural to ask how close to $Z$ we can choose a primitive. 

\begin{definition}[Support estimate]\label{def:ambient-support}
Let $q,r$ be integers with $0\le q<r$, and $\mathcal Z$ a family of subsets of $X_r^{(0)}$.
We say that $\mathcal Z$ satisfies the \emph{$(q,r)$-support estimate}, if for each $R\ge0$, the following holds.
\begin{itemize}
\item If $q=0$, every $0$-cocycle on $X_r$ supported within the $R$-neighborhood of a member of
$\mathcal Z$ vanishes on $X_r$.
\item If $q\ge1$, there is a finite radius $S\ge0$ such that for every $Z\in\mathcal Z$
and every $q$-cocycle $\omega$ on $X_r$ supported on $N_R(Z)$, there is a
$(q-1)$-cochain $u$ on $X_r$ such that
$$
du=\omega,~\mbox{and}~ \operatorname{v-supp}(u)\subseteq N_S(Z).
$$
\end{itemize}
\end{definition}

Since $X_r$ is connected, the case of $q=0$ implies that $N_R(Z)\ne X_r^{(0)}$ for every $Z\in\mathcal Z$ and every $R>0$.

For $0<q<r$, the construction of a primitive for a compactly supported closed $q$-form was inspired by the works of L\"uscher \cite[\S2.2]{luscher} and Chatterjee \cite{chatterjee} on $\mathbb Z^r$. 

\begin{proposition}\label{s3:bounded}
Every uniformly bounded family of vertex subsets of $X_r$ satisfies the $(q,r)$-support estimate for $0\le q<r$.
\end{proposition}
\begin{proof}
Let $\mathcal Z$ be a uniformly bounded family, and $D$ an upper bound for the diameters of its members, and fix
$R\ge0$. Let $\omega$ be a $q$-cocycle on $X_r$ with vertex support $K\subseteq N_R(Z)$ for some $Z\in\mathcal Z$.

We first fix $z_0\in Z$. Since $K\subseteq N_R(Z)\subseteq N_{D+R}(\{z_0\})$, left translation by $z_0^{-1}$ sends $K$ into $L^r$, where $L$ is the finite closed ball of radius $D+R$ centered at the identity in $\Gamma$. Put $L^+=N_1(L)$. We have that each coordinate of a vertex of $(L^+)^r$ is within $D+R+1$ of the identity. Therefore
$$
z_0(L^+)^r\subseteq N_S(\{z_0\})\subseteq N_S(Z), 
$$
where $S=r(D+R+1)$. Left translation is a cubical isometry, thus, if the translated cocycle has a primitive supported in $(L^+)^r$, translating this primitive back gives rise to the required bound with the same $S$ for
every $Z$ and $\omega$. In the following, $K$ denotes a finite subset of a single factor, and we apply the result with $K=L$ to the translated cocycle.

We prove by induction on $r$ that for every finite $K\subseteq\Gamma^{(0)}$ and every $0\leq q<r$, a $q$-cocycle $\omega$ on $\Gamma^r$ with vertex support in $K^r$ vanishes if $q=0$ and has a primitive with vertex support in $(K^+)^r$ if $q>0$. Here, $K^+=N_1(K)$ in $\Gamma$.

\emph{Base case.} For $r=1$, the only degree is $q=0$. Since $\Gamma$ is connected, $\omega$ is constant. Since $\Gamma$ is infinite and $K$ is finite, $\omega$ vanishes everywhere.

\emph{Induction hypothesis.} Let $r\geq 2$ and denote $B=\Gamma^{r-1}$. Assume that for every $0\leq j<r-1$, each $j$-cocycle on $B$ with vertex support in $K^{r-1}$ vanishes if $j=0$, and has a primitive with vertex support in $(K^+)^{r-1}$ if $j>0$.

\emph{Induction step.} Let $0\leq q<r$, and let $\omega$ be a $q$-cocycle on $\Gamma^r$ with vertex support in $K^r$. 

For $q=0$, it is obvious. Suppose now that $q\geq 1$. To reduce the problem to $(q-1)$-cocycles on $B$, we first construct a $(q-1)$-cochain $p$ such that $\omega+dp$ vanishes on all $q$-cells whose first factor is a vertex.

Denote $\Gamma^r=\Gamma\times B$, where $B=\Gamma^{r-1}$. For a vertex $a$ and an edge $e$ of $\Gamma$, we define a $q$-cochain $v_a$ and a $(q-1)$-cochain $w_e$
on $B$ by
$$
 v_a(\eta)=\omega(\{a\}\times\eta),~\mbox{and}~
 w_e(\xi)=\omega(e\times\xi),
$$
where $\eta$ is a $q$-cell and $\xi$ is a $(q-1)$-cell of $B$. By the support condition, we have that $v_a=0$ for $a\notin K$ and $w_e=0$, if either endpoint of $e$ lies outside $K$. Moreover, each $w_e$ has vertex
support in $K^{r-1}$. Indeed, if $w_e(\xi)\ne0$, every vertex of
$e\times\xi$ lies in $K^r$, so every vertex of $\xi$ lies in $K^{r-1}$.
The same argument gives $\operatorname{v-supp}(v_a)\subseteq K^{r-1}$. For $e=[a,a']$ and any $q$-cell $\eta$ of $B$, the codimension-one faces of $e\times\eta$ are $\{a\}\times\eta$, $\{a'\}\times\eta$ and $e\times\xi$ for a codimension one face $\xi$of $\eta$. Thus, we have
$$
0=(d\omega)(e\times\eta)
 =v_a(\eta)+v_{a'}(\eta)+\sum_{\xi\prec\eta}w_e(\xi)
 =v_a(\eta)+v_{a'}(\eta)+(d_Bw_e)(\eta),
$$
where $d_B$ is the coboundary on $B$. Since this holds for every $\eta$, we obtain
$$
d_Bw_e=v_a+v_{a'}.
$$

Now, fix a vertex $o\notin K$. For each $a\in K$, we choose a simple path $P_a$
from $a$ to $o$, and define a $(q-1)$-cochain on $B$ by
$$h_a=\sum_{e\in P_a}w_e.$$
For $a\notin K$, we take $h_a=0$. Since $v_o=0$, we have that 
$$d_Bh_a=v_a$$ 
for $a\in K$. The same identity holds for $a\notin K$. One sees that each $h_a$ has vertex support in
$K^{r-1}$, because each $w_e$ does.

Now, we define a $(q-1)$-cochain $p$ on $\Gamma^r$ by
$$p(\{a\}\times\xi)=h_a(\xi),$$
with zero values on cells whose first factor is an edge. Then $p$ has vertex support inside $K^r$.
Indeed, $h_a(\xi)\ne0$ implies that $a\in K$ and every vertex of
$\xi$ lies in $K^{r-1}$.
Since $$(dp)(\{a\}\times\eta)=(d_Bh_a)(\eta)=v_a(\eta),$$
the cocycle $\omega+dp$ vanishes on cells whose first factor is a vertex. On $e\times\xi$, only the two endpoint faces contribute to $dp$, so $$(\omega+dp)(e\times\xi)=\rho_e(\xi),$$
where $\rho_e=w_e+h_a+h_{a'},$ and $d_B\rho_e=(v_a+v_{a'})+v_a+v_{a'}=0.$ We claim that each $\rho_e$ has vertex support in $K^{r-1}$. This follows from
$$
\operatorname{v-supp}(\rho_e)\subseteq
\operatorname{v-supp}(w_e)\cup\operatorname{v-supp}(h_a)
\cup\operatorname{v-supp}(h_{a'})\subseteq K^{r-1}.
$$
For the first coordinate, we also need to control the endpoints of $e$. Indeed, if $\rho_e\neq 0$, then at least one endpoint of $e$ lies in $K$, since $w_e$,
$h_a$, and $h_{a'}$ all vanish when both endpoints lie outside $K$. Thus, both endpoints of $e$ lie in $K^+$.

Now, each $\rho_e$ is a $(q-1)$-cocycle on $B$, and we can  apply the induction hypothesis. If $q=1$, it gives $\rho_e=0$ for every $e$. Thus, $\omega+dp=0$, and $p$ is the required primitive. If $q\geq 2$, by the induction hypothesis, we obtain a $(q-2)$-cochain $t_e$ on $B$ with $d_Bt_e=\rho_e$, and vertex support in $(K^+)^{r-1}$. We take $t_e=0$ whenever $\rho_e=0$. Define a $(q-1)$-cochain $t$ on $\Gamma^r$ by $$t(e\times\zeta)=t_e(\zeta)$$
for each $(q-2)$-cell $\zeta$ of $B$, with zero values on cells whose first factor is a vertex. Then, $dt$ vanishes on
$\{a\}\times\eta$, and takes the value $(d_Bt_e)(\xi)=\rho_e(\xi)$ on $e\times\xi$. Thus, 
$$dt=\omega+dp,~ \mbox{and}~~d(p+t)=\omega.$$
By our choice of $t_e$, a nonzero value of $t_e(\zeta)$ implies
$\rho_e\ne0$.
If $t(e\times\zeta)\neq 0$, both endpoints of $e$ lie in $K^+$ and all vertices of $\zeta$ lie in $(K^+)^{r-1}$. As a result, the vertex support of $t$, and hence of $p+t$, are contained in $(K^+)^r$.

By the definition of the primitive, we may take $u=p$ if $q=1$ and $u=p+t$ if $q\geq 2$. In either case, we have that 
$$\operatorname{v-supp}(u)\subseteq (K^+)^r.$$
This finishes the proof.
\end{proof}

\subsection{Decomposition of cocycles}

Suppose that $(A_i)_{i\in I}$ and $(B_j)_{j\in J}$ are $t$-disjoint families
whose union covers $Z$. A $q$-cocycle $\omega$ supported near $Z$ can be
written as $\omega=\sum_i a_i+\sum_j b_j$, with $a_i$ and $b_j$ supported
near $A_i$ and $B_j$, respectively. The summands need not be cocycles.
For example, on the graph consisting of a single edge $e=[x,y]$,
the constant $0$-cocycle $1$ is the sum of $\mathbf 1_{\{x\}}$ and
$\mathbf 1_{\{y\}}$, and both coboundaries take the value $1$ on $e$.

Over $\mathbb Z_2$, the identity $d\omega=0$ gives
$\sum_i da_i=\sum_j db_j$. For sufficiently large $t$, we can choose
the decomposition so that the $da_i$ are the row sums and the $db_j$
are the column sums of an array $(\kappa_{ij})$ of $(q+1)$-cocycles.
As the following lemma shows, each $\kappa_{ij}$ is supported in
$N_M(A_i)\cap N_M(B_j)$ for a common radius $M$.
If $du_{ij}=\kappa_{ij}$, replacing $(a_i,b_j)$ by
$(a_i+u_{ij},b_j+u_{ij})$ cancels $\kappa_{ij}$ in both coboundaries
and preserves $a_i+b_j$. This is the correction used in
Proposition~\ref{s3:room}.

\begin{lemma}\label{s3:overlap}
Let $0\leq q\leq r-2$, $R\geq0$ and $t>2R+q+2$.
Let $(A_i)_{i\in I}$ and $(B_j)_{j\in J}$ be families of subsets
of $X_r^{(0)}$, each $t$-disjoint. Set $M=R+q+2$ and define
$$
 Z=\biggl(\bigcup_{i\in I}A_i\biggr)\cup\biggl(\bigcup_{j\in J}B_j\biggr),
 \qquad E_{ij}=N_M(A_i)\cap N_M(B_j).
$$
Then, for every $q$-cocycle $\omega$ on $X_r$ supported on $N_R(Z)$, there are $q$-cochains $a_i$ and $b_j$ supported on $N_M(A_i)$ and $N_M(B_j)$,
respectively, and $(q+1)$-cocycles $\kappa_{ij}$ on $X_r$ with $\operatorname{v-supp}(\kappa_{ij})\subseteq
E_{ij}$ such that
\begin{enumerate}
\item $\omega=\sum_i a_i+\sum_j b_j,$
\item $da_i=\sum_j\kappa_{ij}$
\item $db_j=\sum_i\kappa_{ij}.$
\end{enumerate}
\end{lemma}

\begin{proof}
Let $\omega$ be a $q$-cocycle with $\operatorname{v-supp}(\omega)\subseteq N_R(Z)$, and $\mathcal{C}$ the set of $q$-cells $\tau$ with $\omega(\tau)=1$. For each $\tau\in\mathcal C$, we may choose a vertex $x_\tau$ of $\tau$ and
a point $z_\tau\in Z$ with $d(z_\tau,x_\tau)\leq R$.
Since the sets $A_i$ and $B_j$ cover $Z$, we may write $\mathcal C$
as a disjoint union of subcollections $\mathcal A_i$ and $\mathcal B_j$ such that $z_\tau\in A_i$ for $\tau\in\mathcal A_i$, and $z_\tau\in B_j$ for
$\tau\in\mathcal B_j$. The $q$-cochains $a_i=\mathbf 1_{\mathcal A_i}$
and $b_j=\mathbf 1_{\mathcal B_j}$ then satisfy (1).
For $\tau\in\mathcal A_i$ and $x\in\tau^{(0)}$, we have that
$$d(x,A_i)\leq d(x,x_\tau)+d(x_\tau,z_\tau)\leq q+R$$
Thus $\operatorname{v-supp}(a_i)\subseteq N_{R+q}(A_i)$, and similarly
$\operatorname{v-supp}(b_j)\subseteq N_{R+q}(B_j)$.

Let $Q$ be a $k$-cell with $k\in\{q+1,q+2\}$. For any two $q$-faces
$\tau,\tau'$ of $Q$ belonging to $\mathcal C$, we have
$$
d(z_\tau,z_{\tau'})\leq 2R+d(x_\tau,x_{\tau'})
\leq 2R+k<t.
$$
By $t$-disjointness, at most one $a_i$ and at most one $b_j$ are supported on the set of $q$-faces of $Q$.

For each pair $(i,j)$, we define a $(q+1)$-cochain $\kappa_{ij}$ by
$$
\kappa_{ij}(\sigma)=
\begin{cases}
1,&\text{if }(da_i)(\sigma)=(db_j)(\sigma)=1,\\
0,&\text{otherwise},
\end{cases}
$$
for every $(q+1)$-cell $\sigma$ and extend it linearly to all
$(q+1)$-chains. By (1) and $d\omega=0$, we have that
$$\sum_i(da_i)(\sigma)=\sum_j(db_j)(\sigma).$$
By the preceding estimate with $k=q+1$, each sum has at most one
nonzero term. Thus, either all terms vanish or there is a unique pair
$(i,j)$ such that 
$$(da_i)(\sigma)=(db_j)(\sigma)=1.$$
In either case, (2) and (3) hold on $\sigma$.
Since taking the coboundary enlarges vertex support by at most one
step (Section~\ref{sec:cubical-cochains}), we obtain
$$
\operatorname{v-supp}(\kappa_{ij})\subseteq
\operatorname{v-supp}(da_i)\cap\operatorname{v-supp}(db_j)
\subseteq N_{R+q+1}(A_i)\cap N_{R+q+1}(B_j)\subseteq E_{ij}.
$$

Finally, fix $i$ and a $(q+2)$-cell $Q$. If $\kappa_{ij}(\sigma)\ne0$
for some $\sigma\prec Q$, then $(db_j)(\sigma)\ne0$. So, $b_j$ is
nonzero on a $q$-face of $Q$. The estimate with $k=q+2$ therefore
implies that, for all but at most one $j$, $\kappa_{ij}$ vanishes
on every $(q+1)$-face of $Q$. It follows from (2) that
$$
0=(d^2a_i)(Q)=\sum_{\sigma\prec Q}\sum_j\kappa_{ij}(\sigma)
=\sum_j(d\kappa_{ij})(Q).
$$
Since at most one summand can be nonzero, we have
$$(d\kappa_{ij})(Q)=0$$
for every $j$. This finishes the proof.
\end{proof}

Now, we propagate the support estimate along the decomposition in the spirit of Guentner--Tessera--Yu \cite{gty}. 

Recall that $\D_0$ denotes the set of all bounded families of subspaces. For an ordinal $\alpha>0$, a family $\mathcal Z$ belongs to $\D_\alpha$ if for each $t>0$ there are $\beta<\alpha$ and $\mathcal Y\in\D_\beta$ with $\mathcal Z\xrightarrow{t}\mathcal Y$. A family has FDC (in the sense of Definition~\ref{def:fdc}) when it belongs to some $\D_\alpha$ with $\alpha$ countable.

To apply induction to the overlaps $E_{ij}$ in Lemma~\ref{s3:overlap},
we need the following permanence property of $\D_\gamma$.
Let $\mathcal U$ and $\mathcal V$ be metric families with
$\mathcal V\in\D_\gamma$.
Suppose that for every $U\in\mathcal U$ there are $V_U\in\mathcal V$
and a map $p_U:U\to V_U$ such that
$$
 \lambda^{-1}d_U(x,y)-c\leq d_{V_U}(p_U(x),p_U(y))
 \leq\lambda d_U(x,y)+c
$$
for all $x,y\in U$, with $\lambda\geq 1$ and $c\geq 0$ independent
of $U$. Then $\mathcal U\in\D_\gamma$. Taking the maps $p_U$ to
be inclusions gives the special case of families of subspaces.

For the support estimates, the Proposition~\ref{s3:bounded} proves the case $\alpha=0$. For the induction step, we first consider the range $q+1<r$,
since Lemma~\ref{s3:overlap} gives rise to cocycles of degree $q+1$.

\begin{proposition}\label{s3:room}
Let $\alpha>0$ and $r\geq2$. Suppose that for every $\beta<\alpha$,
each family in $\D_\beta$ of subsets of $X_r^{(0)}$ satisfies the
$(k,r)$-support estimate for all $0\leq k<r$. Then, every family
$\mathcal Z\in\D_\alpha$ of subsets of $X_r^{(0)}$ satisfies the
$(q,r)$-support estimate for $0\leq q\leq r-2$.
\end{proposition}

\begin{proof}
Fix $0\leq q\leq r-2$ and $R\geq0$. Let $M=R+q+2$, and
$t>2R+q+2$. Since $\mathcal Z\in\D_\alpha$, there exist $\beta<\alpha$
and $\mathcal Y\in\D_\beta$ with $\mathcal Z\xrightarrow{t}\mathcal Y$.
For each $Z\in\mathcal Z$, denote
$$
 Z=\biggl(\bigcup_{i\in I_Z}A_i^Z\biggr)\cup
   \biggl(\bigcup_{j\in J_Z}B_j^Z\biggr),
 \qquad E_{ij}^Z=N_M(A_i^Z)\cap N_M(B_j^Z),
$$
where $(A_i^Z)_{i\in I_Z}$ and $(B_j^Z)_{j\in J_Z}$ are each $t$-disjoint and all pieces belong to $\mathcal Y$. We write
$$
 \begin{aligned}
 \mathcal P&=\bigcup_{Z\in\mathcal Z}
 \Bigl(\{A_i^Z:i\in I_Z\}\cup\{B_j^Z:j\in J_Z\}\Bigr),\\
 \mathcal E&=\bigcup_{Z\in\mathcal Z}
 \bigl\{E_{ij}^Z:(i,j)\in I_Z\times J_Z,\ E_{ij}^Z\ne\varnothing\bigr\}.
 \end{aligned}
$$
Since $\mathcal P\subseteq\mathcal Y$, we have $\mathcal P\in\D_\beta$. For $E=E_{ij}^Z\ne\varnothing$, choose $p:E\to A_i^Z$
with $d(x,p(x))\leq M$ for every $x\in E$. Then
$$
|d(p(x),p(y))-d(x,y)| \leq 2M,
$$
for all $x, y\in E$. Thefefore, $\mathcal{E}\in\D_\beta$ by permanence with $\lambda=1$ and $c=2M$.

Since $\beta<\alpha$ and $q+1<r$, the induction hypothesis gives the $(q+1,r)$-support estimate for $\mathcal E$ and the
$(q,r)$-support estimate for $\mathcal P$. We define
$$
 S_1=\min\left\{\,s\in\mathbb Z\;\middle|\;
 \begin{aligned}
 &\forall\, E\in\mathcal E,\ \forall\,\kappa\in C^{q+1}(X_r)
   \text{ with } d\kappa=0 \text{ and } \operatorname{v-supp}(\kappa)\subseteq E,\\
 &\exists\, h\in C^q(X_r)
   \text{ with } dh=\kappa \text{ and } \operatorname{v-supp}(h)\subseteq N_s(E)
 \end{aligned}
 \,\right\}.
$$
Let $L=M+S_1$. For $q>0$, we define
$$
 S_2=\min\left\{\,s\in\mathbb Z\;\middle|\;
 \begin{aligned}
 &\forall\, P\in\mathcal P,\ \forall\,\eta\in C^q(X_r)
   \text{ with } d\eta=0 \text{ and } \operatorname{v-supp}(\eta)\subseteq N_L(P),\\
 &\exists\, v\in C^{q-1}(X_r)
   \text{ with } dv=\eta \text{ and } \operatorname{v-supp}(v)\subseteq N_s(P)
 \end{aligned}
 \,\right\}.
$$

Fix $Z\in\mathcal Z$ and omit the superscript $Z$ for brevity. Let $\omega$ be
a $q$-cocycle on $X_r$ with $\operatorname{v-supp}(\omega)\subseteq N_R(Z)$.
By Lemma~\ref{s3:overlap}, we have that
$$
 \omega=\sum_i a_i+\sum_j b_j,\qquad
 da_i=\sum_j\kappa_{ij},\qquad db_j=\sum_i\kappa_{ij},
$$
where $a_i,b_j$ are supported on $N_M(A_i),N_M(B_j)$, respectively, and each $\kappa_{ij}$ is a $(q+1)$-cocycle supported on $E_{ij}$. Since $\kappa_{ij}\ne0$ implies $E_{ij}\in\mathcal E$, by the definition of $S_1$, we obtain a $q$-cocycle $u_{ij}\in C^q(X_r)$ such that 
$$
 du_{ij}=\kappa_{ij},\qquad
 \operatorname{v-supp}(u_{ij})\subseteq N_{S_1}(E_{ij})
 \subseteq N_L(A_i)\cap N_L(B_j).
$$

For $x\in X_r^{(0)}$ and $s\geq0$, it follows from te $t$-disjointness that
$$
 \max\bigl\{\#\{i:x\in N_s(A_i)\},\ \#\{j:x\in N_s(B_j)\}\bigr\}
 \leq \#N_s(\{x\})<\infty.
$$
For any $q$-cell $\tau$ and $x\in\tau^{(0)}$, it is obvious that
$$\#\{(i,j):u_{ij}(\tau)\ne0\}\leq(\#N_L(\{x\}))^2.$$
Since each cell has finitely many faces, $d$ acts term by term. Let
$$
 a'_i=a_i+\sum_j u_{ij},\qquad b'_j=b_j+\sum_i u_{ij}.
$$
We have
$$
 \begin{aligned}
 da'_i&=da_i+\sum_j\kappa_{ij}=0,
 &\operatorname{v-supp}(a'_i)&\subseteq N_L(A_i),\\
 db'_j&=db_j+\sum_i\kappa_{ij}=0,
 &\operatorname{v-supp}(b'_j)&\subseteq N_L(B_j),
 \end{aligned}
$$
and
$$
 \sum_i a'_i+\sum_j b'_j=\omega+\sum_{i,j}(u_{ij}+u_{ij})=\omega.
$$

If $q=0$, the $(0,r)$-support estimate for $\mathcal P$ forces all $a'_i$ and $b'_j$ to vanish, hence $\omega=0$.
If $q>0$, the choice of $S_2$ gives rise to  $v_i,w_j\in C^{q-1}(X_r)$ with
$$
 \begin{aligned}
 dv_i&=a'_i,&\operatorname{v-supp}(v_i)&\subseteq N_{S_2}(A_i),\\
 dw_j&=b'_j,&\operatorname{v-supp}(w_j)&\subseteq N_{S_2}(B_j).
 \end{aligned}
$$
By the same finiteness bound with $s=S_2$, the sum $u=\sum_i v_i+\sum_j w_j$ is well defined. Since $A_i,B_j\subseteq Z$, we have that
$$
 du=\sum_i a'_i+\sum_j b'_j=\omega,\qquad
 \operatorname{v-supp}(u)\subseteq N_{S_2}(Z).
$$
Thus $S=S_2$ is independent of $Z$ and $\omega$. This finihes the proof. 
\end{proof}

\subsection{The \texorpdfstring{$(q,q+1)$}{(q, q+1)}-support estimate}
The proof of Proposition~\ref{s3:room} uses the $(q+1,r)$-support
estimate to find the primitive $u_{ij}$ for $\kappa_{i,j}$ (i.e.,~$du_{ij}=\kappa_{ij}$). When $r=q+1$, the required
estimate is in top degree, beyond the range $k<r$ of the induction
hypothesis. To overcome this difficulty, we need to transfer the original $q$-cocycle from $X_{q+1}$ to $X_{q+2}$ under the assumption that 
$H\simeq H\times H$.

Let $q\ge1$ and denote $X=A\times B$ and $Y=A'\times B$, where $A=\Gamma$,
$A'=\Gamma^2$, and $B=\Gamma^q$. Under the assumption that $H\simeq H\times H$, we fix a
quasi-isometry of the horizontal vertex sets
$$
 f:(A')^{(0)}=H\times H\longrightarrow A^{(0)}=H.
$$
Define a map $g:A^{(0)}\to (A')^{(0)}$ by choosing, for each $a\in A^{(0)}$, a
vertex $g(a)$ such that
$$
 d_A(a,f(g(a)))=\min_{s\in (A')^{(0)}} d_A(a,f(s)).
$$
Since the image of $f$ is coarsely dense, we have that
$$\sup_{a}d_A(a,f(g(a)))<\infty.$$
Combining this bound with the quasi-isometry inequalities for $f$, we obtain that $g$ is a quasi-isometry. For each $s\in (A')^{(0)}$, it is obvious that $f(g(f(s)))=f(s)$.
The lower bound for the $(\lambda,C)$-quasi-isometry $f$ implies that
$$d_{A'}(s,g(f(s)))\le\lambda C.$$
Thus, $g$ is a quasi-inverse of $f$.

For $h\in\{f,g\}$ and each oriented edge $e=[u,v]$ in the source $1$-skeleton,
choose a shortest edge path $h(e)$ from $h(u)$ to $h(v)$ with $h(e^{-1})=h(e)^{-1}$.
Extend $h$ to edge paths by concatenation. By the upper quasi-isometry inequalities
and the preceding bounds, there exists $L\ge1$ such that
$$
 \max\bigl\{|f(e')|,\,|g(e)|,\,d_A(a,f(g(a))),\,d_{A'}(s,g(f(s)))\bigr\}\le L
$$
for every vertex $a$ and edge $e$ of $A$ and every vertex $s$ and edge $e'$ of $A'$.
The bounds on edge lengths imply that $f$ and $g$ are $L$-Lipschitz on vertices.
Hence the maps
$$\begin{aligned}
 F:Y^{(0)}&\longrightarrow X^{(0)}, & F(s,b)&=(f(s),b),\\
 J:X^{(0)}&\longrightarrow Y^{(0)}, & J(a,b)&=(g(a),b)
\end{aligned}$$
are $L$-Lipschitz for the $\ell^1$-metrics.

Fix a cell $\eta$ of $B$. For a vertex $a$ of $A$ and an edge $e=[a,a']$ of $A$, we define
$$
 T(\{a\}\times\eta)=\{g(a)\}\times\eta,~\mbox{and}~~
 T(e\times\eta)=\sum_{j=1}^{\ell} e'_j\times\eta,
$$
where $g(e)=e'_1\cdots e'_\ell$. Since $A$ is a graph, these formulas determine $T:C_*(X)\to C_*(Y)$ by linearity. Over $\mathbb Z_2$ the interior vertices of $g(e)$ cancel,
so $\partial(\sum_j e'_j)=g(a)+g(a')$. Since $T$ keeps the $B$ factor fixed,
we have that $\partial T=T\partial$.

The pullback $T^*$ maps a cochain $c$ on $Y$ to the cochain $c\circ T$ on $X$.
More precisely, in degree $k$,

\begin{align*}
   T^*:C^k(Y)&\to C^k(X)\\
   (T^*c)(\tau)&=c(T\tau),
\end{align*}
for all $\tau\in C_k(X)$. Let $\mathcal Z$ be a family of vertex subsets of $X=A\times B$, and fix
$R\ge0$. Given $Z\in\mathcal Z$, let $\omega$ be a $q$-cocycle on $X$ with
$\operatorname{v-supp}(\omega)\subseteq N_R(Z)$. We seek a $q$-cocycle
$\Omega$ on $Y$ and a $(q-1)$-cochain $\chi$ on $X$ such that
$$T^*\Omega=\omega+d\chi.$$

For a primitive $U$ of $\Omega$, it follows from the identity $dT^*=T^*d$ that
$$
 d(T^*U+\chi)=T^*(dU)+d\chi=T^*\Omega+d\chi=\omega.
$$
Thus, $T^*U+\chi$ is a primitive of $\omega$ on $X$.

Let $m=(L+1)^2$. For any $a\in A^{(0)}$ and $Z\in\mathcal Z$, we define the slice of $B^{(0)}$ by
$$
 E_{a,Z}=\{b\in B^{(0)}: d_X((a,b),Z)\le R+m\}.
$$

\begin{lemma}\label{s3:transfer}
Suppose that the family 
$\{E_{a,Z}:a\in A^{(0)},\,Z\in\mathcal{Z}\}_{(a,Z)\in A^{(0)}\times \mathcal{Z}}$ of slices of $B^{(0)}$ satisfies the $(q-1,q)$-support estimate in $B$. Then, there exists a constant $S<\infty$ such that for every $Z\in\mathcal Z$ and every $q$-cocycle $\omega$ on $X$ supported on $N_R(Z)$, there exists a $q$-cocycle $\Omega$ on $Y$ with $ \operatorname{v-supp}(\Omega)\subseteq N_S(J(Z))$ and a $(q-1)$-cochain $\chi$ on $X$ with $ \operatorname{v-supp}(\chi)\subseteq N_S(Z)$, satisfying that
$$
T^*\Omega=\omega+d\chi.
$$
\end{lemma}

\begin{proof}
Let $Z\in\mathcal{Z}$ and $\omega$ be a $q$-cocycle $\omega$ on $X$ supported on $N_R(Z)$. For a $k$-cochain
$c$ on $X$ or $Y$ and an $i$-cell $\sigma$ of the first factor, we define
$c_\sigma\in C^{k-i}(B)$ by 
$$c_\sigma(\eta)=c(\sigma\times\eta)$$ 
for each $(k-i)$-cell $\eta$ of $B$. 
Then, we have that 
$$
(dc)_\sigma=d_Bc_\sigma+\sum_{\tau\prec\sigma}c_\tau,
$$
where $d_B$ is the coboundary on $B$.

For each vertex $a$ and edge $e$ of $A$, we denote
$$v_a=\omega_a\in C^q(B), \quad w_e=\omega_e\in C^{q-1}(B).$$
Since $d\omega=0$, we have $d_Bv_a=0$ and
$d_Bw_{[a,a']}=v_a+v_{a'}$. For any edge path $P=(a_0,\ldots,a_n)$ in $A$,
$$
w(P):=\sum_{i=1}^n w_{[a_{i-1},a_i]},\qquad
 d_Bw(P)=\sum_{i=1}^n(v_{a_{i-1}}+v_{a_i})=v_{a_0}+v_{a_n}.
$$
Thus $w(P^{-1})=w(P)$, and $d_Bw(P)=0$ if $P$ is a loop.

If $P$ starts at $a$ and $|P|\le m$, both $v_a$ and $w(P)$ are supported
in $E_{a,Z}$. For $v_a$ this follows from the support of $\omega$.
If $w(P)(\eta)\ne0$, then
$\omega(e\times\eta)\ne0$ for some edge $e$ of $P$. For any endpoint $u$
of $e$ and $b\in\eta^{(0)}$ we have that
$$d_X((a,b),Z)\le d_A(a,u)+R\le m+R.$$

By the $(q-1,q)$-support estimate for the slices at radius zero, there
is a constant $V<\infty$, independent of $Z$ and $\omega$, such that
for every loop $P$ based at $a$ with $|P|\le m$ we can choose
$h(P)\in C^{q-2}(B)$ with $\operatorname{v-supp}(h(P))\subseteq N_V(E_{a,Z})$ satisfying that
$$
 d_Bh(P)=w(P).
$$
For $q=1$, the estimate imlies that $w(P)=0$, so we take $h(P)=0$ and $V=0$.

Now, we are ready to construct $\Omega$. For each square $\sigma$ of $A'$, choose a path $Q_\sigma$ traversing
its boundary once from a vertex $s$. Then $P_\sigma=f(Q_\sigma)$ is a
loop based at $f(s)$ with $|P_\sigma|\le4L\le m$.
Define $\Omega\in C^q(Y)$ by
$$
 \Omega_s=v_{f(s)},\qquad
 \Omega_{e'}=w(f(e')),\qquad
 \Omega_\sigma=h(P_\sigma).
 $$
For $e'=[s,t]$, we have that
$$
 \begin{aligned}
 (d\Omega)_s&=d_Bv_{f(s)}=0,\\
 (d\Omega)_{e'}&=d_Bw(f(e'))+v_{f(s)}+v_{f(t)}=0,\\
 (d\Omega)_\sigma&=d_Bh(P_\sigma)+\sum_{e'\prec\sigma}w(f(e'))
 =w(P_\sigma)+w(P_\sigma)=0.
 \end{aligned}
$$
Thus $d\Omega=0$ since $\dim A'=2$.

In th next, we construct $\chi$. By the definition of $T$,
$$
 (T^*\Omega)_a=v_{f(g(a))},\qquad
 (T^*\Omega)_e=\sum_{e'\in g(e)} w(f(e'))=w(f(g(e))).
$$
Let $c_a$ be a shortest path from $a$ to $f(g(a))$. For each edge of
$A$, fix an orientation $e=[a,a']$ and form the loop based at $a$
$$
 P_e=c_a\,f(g(e))\,c_{a'}^{-1}\,e^{-1},\qquad
 |P_e|\le L+L^2+L+1=m.
$$
We define $\chi\in C^{q-1}(X)$ by $\chi_a=w(c_a)$ and $\chi_e=h(P_e)$. Then
$$
 \begin{aligned}
 (d\chi)_a&=d_Bw(c_a)=v_a+v_{f(g(a))}=\omega_a+(T^*\Omega)_a,\\
 (d\chi)_e&=d_Bh(P_e)+\chi_a+\chi_{a'}=w(P_e)+w(c_a)+w(c_{a'})\\
 &=w_e+w(f(g(e)))=\omega_e+(T^*\Omega)_e.
 \end{aligned}
$$
Therfore, we obtain that 
$$T^*\Omega=\omega+d\chi.$$

Since $|f(e')|,|c_a|\le L\le m$, the bounds for $v_a$, $w(P)$ and $h(P)$
imply that for any cells $\sigma$ of $A'$ and $\tau$ of $A$ there exist
$s\in\sigma^{(0)}$ and $a\in\tau^{(0)}$ such that
$$
 \operatorname{v-supp}(\Omega_\sigma)\subseteq N_V(E_{f(s),Z}),
 \qquad
 \operatorname{v-supp}(\chi_\tau)\subseteq N_V(E_{a,Z}).
$$
Here, we take the initial vertex for each oriented edge, and the initial
vertex of $Q_\sigma$ for each square $\sigma$.

Put $D=R+m+V$. If $b\in N_V(E_{a,Z})$, then $d_X((a,b),Z)\le D$.
Thus, for $a'\in\tau^{(0)}$ and $b\in\operatorname{v-supp}(\chi_\tau)$,
$$d_X((a',b),Z)\le d_A(a',a)+D\le1+D.$$

For $s'\in\sigma^{(0)}$ and $b\in\operatorname{v-supp}(\Omega_\sigma)$, sice $J$ is $L$-Lipschitz, we have that
$$
 \begin{aligned}
 d_Y((s',b),J(Z))
 &\le d_{A'}(s',s)+d_{A'}(s,g(f(s)))+L\,d_X((f(s),b),Z)\\
 &\le 2+L+LD.
 \end{aligned}
$$
Since $L\geq 1$, the radius $S=2+L+L(R+m+V)$ works for all $Z$ and $\omega$. This finishes the proof.
\end{proof}

Now, we are ready to study the cocyles in the case of $q+1$ factors.
\begin{proposition}\label{s3:critical}
Let $\alpha$  be an ordinal at which the $(k,r)$-support estimates hold for $0\leq k\leq r-2$. Then, for each $q\ge0$, every family $\mathcal Z\in\D_\alpha$ of vertex subsets of $X_{q+1}$ satisfies the $(q,q+1)$-support estimate.
\end{proposition}

\begin{proof}
For the fixed level $\alpha$, we shall prove the theorem by induction on $q$. For $q=0$, suppose that $X_1$ is a nonzero $0$-cocycle supported on $N_R(Z)$ of some $Z\in\mathcal Z$. Since $X_1$ is connected, the cocycle is the constant $1$, so
$N_R(Z)=X_1^{(0)}$. The inclusion $Z\hookrightarrow X_1^{(0)}$ is therefore
a quasi-isometry. The hypothesis of $H\simeq H\times H$ implies that $X_1^{(0)}\simeq X_2^{(0)}$.
Since $\{Z\}\in\D_\alpha$, therefore, $\{X_2^{(0)}\}\in\D_\alpha$.
The $(0,2)$-support estimate of Proposition~\ref{s3:room} for this singleton
family would force the constant $1$ on $X_2$ to
vanish.

For $q\geq 1$, let $R\geq 0$. For each $Z\in\mathcal Z$ and each $q$-cocycle
$\omega$ on $X=X_{q+1}$ supported on $N_R(Z)$, we will construct a primitive
supported on $N_{S_*}(Z)$, with one $S_*$ for all $Z$ and $\omega$.
At the level $\alpha$, we have that
$$
 \begin{aligned}
 &(q-1,q)\text{ on }B=X_q &&\text{by induction on }q,\\
 &(q,q+2)\text{ on }Y=X_{q+2} &&\text{by Proposition~\ref{s3:room}.}
 \end{aligned}
$$
The estimate on $B$ implies the slice hypothesis of Lemma~\ref{s3:transfer},
and the estimate on $Y$ gives a primitive after transfer. For $q=1$,
the $(0,1)$-estimate gives vanishing on the slices in $X_1$, and the
$(1,3)$-estimate supplies the primitive on $X_3$.

For $b\in E_{a,Z}$, we choose $z_b\in Z$ within $R+m$ of $(a,b)$. For any two
vertices $b,b'$ of this slice,
$$
 \big|d_X(z_b,z_{b'})-d_B(b,b')\big|\leq 2(R+m).
$$
So, the slice family belongs to $\D_\alpha$. Similarly, by the common quasi-isometry bounds on the restrictions of $J$, we have that
$$\{J(Z):Z\in\mathcal{Z}\}\in \D_\alpha.$$

The slice estimate now allows us to apply Lemma~\ref{s3:transfer} to
$\omega$. We obtain a $q$-cocycle $\Omega$ on $Y$ and a $(q-1)$-cochain
$\chi$ on $X$ with $T^*\Omega=\omega+d\chi$. They are supported within the
$S$-neighborhood of $J(Z)$ and $Z$, respectively. The $(q,q+2)$-support estimate on $Y$ gives rise to a primitive $U$ of $\Omega$
supported within $S_U$-neighborhood of $J(Z)$. Let $u=T^*U+\chi$. Since $T^*$ commutes
with $d$, we have that
$$
 du=T^*(dU)+d\chi=T^*\Omega+d\chi=\omega.
$$

Let $x\in\operatorname{v-supp}(T^*U)$. Choose a cell $\tau$ with vertex
$x$ on which $T^*U$ is nonzero and a summand $\eta$ of $T\tau$ on which
$U$ is nonzero. The $B$ factor is unchanged by $T$, so $\eta$ has a
vertex $y$ with the same $B$ coordinate as $x$. If the first factor of
$\tau$ is a vertex, then $y=Jx$. 
If it is an edge $e$, the first coordinate of $y$ lies on the path $g(e)$ of length at most $L$. Hence $d_Y(Jx,y)\leq L$. Since $y\in\operatorname{v-supp}(U)$, $d_Y(y,Jz)\le S_U$ for some some $z\in Z$. Applying the $L$-Lipschitz map $F$ and $d_X(w,FJw)\leq L$ at $w=x,z$, we obtain that
$$
 d_X(x,z)\le 2L+L\,d_Y(Jx,Jz)\le 2L+L(L+S_U).
$$
Thus, $u=T^*U+\chi$ is supported on $N_{S_*}(Z)$ where $S_*=\max\{S,2L+L(L+S_U)\}$. This finishes the proof.
\end{proof}

\subsection{The obstruction in degree zero}
We apply the degree-zero support estimate to the constant cocycle on
the whole Cayley graph.

\begin{proof}[Proof of Theorem~\ref{thm}]
Assume that $H\simeq H\times H$. Proposition~\ref{s3:bounded} gives the
base case of the transfinite induction, and Propositions~\ref{s3:room}
and~\ref{s3:critical} give the support estimates at each higher level.
For the sake of contradiction, we assume that $H$ has the FDC. The singleton family $\{X_1^{(0)}\}$ belongs to some $\D_\alpha$, and hence satisfy the $(0,1)$-support estimate. Take $Z=X_1^{(0)}$ and $R=0$. The constant $0$-cocycle $1$ has vertex support $Z=N_0(Z)$. By the Definition~\ref{def:ambient-support}, it vanishes,an this is a contradiction. Therefore, $H$ does not have FDC.
\end{proof}

\markboth{\MakeUppercase{\shortauthors}}{\shorttitle}
\section{Proof of the main theorem}\label{sec:main-proof}

Let $G$ be the first Grigorchuk group equipped with the left invariant word length metric associated with the generating subset $S=\{a^{\pm1},b^{\pm1},c^{\pm1},d^{\pm1}\}$. The Cartesian product $G\times G$ is endowed with the $\ell^1$-metric.

\begin{theorem}\label{thm:grigorchuk-square}
The first Grigorchuk group $G$ is quasi-isometric to $G\times G$.
\end{theorem}

\begin{proof}
We prove that $G$ and $G\times G$ are commensurable (cf.~\cite[Theorem~2.2, p.~268]{grig}).
Let $H$ be the pointwise stabilizer of the first level $\{0,1\}$. Since $a$ interchanges $0$ and $1$, we have $[G:H]=2$.
For $g\in G$ and $i\in\{0,1\}$, the section $g_i\in\operatorname{Aut}(T)$ is defined by
$$
g(iw)=g(i)\,g_i(w),~\forall~ w\in\{0,1\}^*.
$$
By Definition~\ref{def:first-grigorchuk}, the sections of $a,b,c,d$ belong to $G$. By the identities
$$
 (gh)_i=g_{h(i)}h_i,\qquad (g^{-1})_i=(g_{g^{-1}(i)})^{-1}
$$
show that the same holds for every $g\in G$.
For $h,k\in H$ we have $(hk)_i=h_i k_i$, so the map
$$ \psi:H\longrightarrow G\times G$$
 by $ \psi(h)=(h_0,h_1)$ is a homomorphism. It is injective since an element of $H$ with trivial sections fixes every vertex. Write $K=\psi(H)$. Since $\psi(aha)=(h_1,h_0)$ for $h\in H$, interchanging the coordinates preserves $K$.

In the next, we show that $G\times G=(D\times\{1\})K$, where $D=\langle a,d\rangle$.
Indeed, by the recursion, we have that
$$
 \psi(b)=(a,c),~ \psi(c)=(a,d),~\psi(d)=(1,b),~ \psi(aca)=(d,a).
$$
The first coordinates lie in $D$ and the second coordinates generate $G$. Thus, for every $y\in G$ there is an $x\in D$ with $(x,y)\in K$. By symmetry, $(y,x)\in K$ as well. Given $(g,h)\in G\times G$, we choose $u\in D$ with $(g,u)\in K$ and then $v\in D$ with
$(v,hu^{-1})\in K$.
It follows that
$$
 (g,h)=(v^{-1},1)(v,hu^{-1})(g,u)\in(v^{-1},1)K.
$$

It remains to bound the order of $D$. The identities
$$
 \psi(b^2)=(1,c^2),~ \psi(c^2)=(1,d^2),~ \psi(d^2)=(1,b^2)
$$
show by simultaneous induction on the length of $w$ that $b^2,c^2,d^2$ fix every finite word $w$. Thus $b^2=c^2=d^2=1$. Since $a^2=1$ and $\psi((ad)^2)=\psi(ada)\psi(d)=(b,1)(1,b)=(b,b)$, we have $(ad)^4=1$. As $a(ad)a=(ad)^{-1}$, every element of $D$ has the form $(ad)^k$ or $(ad)^ka$ with $0\leq k<4$. Together with the factorization above, it follows that
$$[G\times G:K]\le |D|\le 8.$$

Since $[G:H]=2$, the subgroup $H$ admits a finite symmetric generating subset $U$. Equip $H$ and $K$ with the word metrics associated with $U$ and $\psi(U)$, respectively. In the diagram
$$
 G\ \hookleftarrow\ H\ \xrightarrow{\ \psi\ }\ K\ \hookrightarrow\ G\times G,
$$
the middle map is an isometry. Both inclusions are quasi-isometries by Section~\ref{prelim}, since $H$ and $K$ have finite index in their respective ambient groups. Thus $G\simeq G\times G$.
\end{proof}

Put everything together, we have our main result. 
\begin{mainrestatement}[Main theorem]
\mainTheoremStatement
\end{mainrestatement}

\section{An application to weak hyperbolic dimension}\label{remarks}
In this section, we apply to result of $G\simeq G\times G$ to hyperbolic dimensions. 

The \emph{hyperbolic dimension} was introduced by Buyalo--Schroeder \cite{bs} to study quasi-isometric embeddings of negatively curved spaces. Let $X$ be a metric space. For an integer $N\geq 1$ and a number $R>0$, a subset $U\subseteq X$ is said to be \emph{$(N,R)$-large-scale doubling} if, for every $x\in X$ and $s\ge R$, there are at most $N$ balls of radius $s$ with centers in $X$ covering $U\cap B_X(x,2s)$.

For $n\in\mathbb{Z}$, we say that $\operatorname{hyperdim}(X)\leq n$, if for every $r>0$, there are an integer $N\geq 1$, a number $R>0$, and a cover $\mathcal U=\bigcup_{j=1}^{n+1}\mathcal U_j$ of $X$ satisfying the following.
\begin{enumerate}
\item[(1)] Each family $\mathcal{U}_j$ is $r$-disjoint;
\item[(2)] Every $U\in\mathcal{U}$ is $(N,R)$-large-scale doubling;
\item[(3)] For every finite subfamily $\mathcal F\subseteq\mathcal U$, there exists an $R_{\mathcal{F}}>0$, such that $\bigcup_{U\in\mathcal F}U$ is $(N,R_{\mathcal F})$-large-scale doubling.
\end{enumerate}

In 2014, Cappadocia \cite[Definitions~6.1.1--6.1.2]{cappadocia} introduced \emph{weak hyperbolic dimension} by dropping the condition on finite unions while retaining uniform large-scale doubling for the individual members of a cover.

For $n\in\mathbb{Z}$, we denote $\operatorname{w{\rm -hyperdim}}(X)\leq n$, if for any $r>0$, there are an integer $N\geq 1$, a constant $R>0$, and a cover $\mathcal{U}=\bigcup_{j=1}^{n+1}\mathcal U_j$ of $X$, such that 
\begin{enumerate}
\item[(1)] every family $\mathcal U_j$ is $r$-disjoint;
\item[(2)] every $U\in\mathcal{U}$ is $(N,R)$-large-scale doubling.
\end{enumerate}

In both cases, the dimensions are the least such integer $n\ge0$, or $\infty$ if none exists.
By the definitions, we can see that 
$$\operatorname{w\text{-}hyperdim}(X)\le\operatorname{hyperdim}(X).$$
Nicas--Rosenthal \cite[\S9.4, p.~166]{nr} asked the following question
for $G$ (as well as for Thompson's group $F$ and for $\operatorname{Out}(F_n)$ with $n\geq 3$).

\begin{question}
    Does the first Grigorchuk group $G$ have finite weak hyperbolic dimension?
\end{question}

By \cite[Theorem~9.29]{nr}, weak hyperbolic dimension at most one implies
FDC. Thus Theorem~\ref{thm:first-grigorchuk} gives
$\operatorname{w\text{-}hyperdim}(G)\ge2$. To exclude all finite values,
we use the quasi-isometry $G\simeq G\times G$ from
Theorem~\ref{thm:grigorchuk-square}.

\begin{proposition}
Let $d_S$ be the left-invariant proper word metric associated with any finite symmetric generating subset $S$ of the first Grigorchuk group $G$. Then
$$
\operatorname{w\text{-}hyperdim}(G,d_S)=\infty.
$$
\end{proposition}

\begin{proof}
For the sake of contradiction, suppose $\operatorname{w\text{-}hyperdim}(G)\le m-1$ for some integer $m\geq 1$.
Following Theorem~\ref{thm:grigorchuk-square}, we have that $G\simeq G^m$ with the $\ell^1$-metric. By quasi-isometry invariance
\cite[Proposition~6.1.5]{cappadocia}, the same bound holds for $G^m$. Choose a cover $\mathcal U=\bigcup_{j=1}^m\mathcal U_j$ of $G^m$ in which each $\mathcal U_j$ is $(m+1)$-disjoint and all pieces are $(N,R_0)$-large-scale doubling for fixed $N,R_0$.

For each integer $R\ge1$, denote $B_R=B_G(1,R)$ and $v(R)=|B_R|$. Let $k\geq 0$ be the least integer with $2^{-k}mR\le2R_0$.
Since $B_R^m$ lies in a ball of radius $mR$, iterating the doubling condition $k$ times covers $U\cap B_R^m$ by at most $N^k$ balls of radius $2R_0$ for every $U\in\mathcal{U}$. These balls have uniformly bounded
cardinality and $k=O(\log(R+1))$. Thus, for constants ($C,D$ independent of $R$), we have
$$
 M_R:=\sup_{U\in\mathcal U}|U\cap B_R^m|\le C(R+1)^D.
$$

For each $x\in G^m$, assign a label $\lambda(x)\in\mathcal U$ with $x\in\lambda(x)$. For each $g\in B_R$, we choose a geodesic from $1$ to $g$ and extend it to $R$ steps by repeating $g$. Denote this path by $\gamma_g$.
For $\mathbf g=(g_1,\ldots,g_m)\in B_R^m$, label each
$t\in\{0,\ldots,R\}^m$ by $\lambda(\Phi_{\mathbf g}(t))$, where $\Phi_{\mathbf g}(t)=\bigl(\gamma_{g_1}(t_1),\ldots,\gamma_{g_m}(t_m)\bigr)\in B_R^m.$

For each label, take the union of $Q_t=(t+[-1/2,1/2]^m)\cap[0,R]^m$ over the vertices $t$ with that label.
These unions then form a finite closed cover of $[0,R]^m$. If $Q_t\cap Q_{t'}\neq \varnothing$, then $|t_j-t'_j|\le1$ for all $j$.
So 
$$d(\Phi_{\mathbf g}(t),\Phi_{\mathbf g}(t'))\le m.$$
By disjointness, at most one label from each $\mathcal U_j$ occurs at any point, so the multiplicity is at most $m$.
By Lebesgue's covering theorem \cite[Theorem~1.8.15]{engelking}, some member meets two opposite faces. Since $Q_t$ meets a face only if $t$ lies on it, the same label occurs on both faces.

Let $A_i\subseteq B_R^m$ consist of the tuples $\mathbf g$ for which some label occurs on both faces $t_i=0$ and $t_i=R$. Thus $$B_R^m=\bigcup_{i=1}^m A_i.$$

Fix $i$ and the other $m-1$ endpoints $\widehat{\mathbf g}=(g_j)_{j\ne i}$. Since $\gamma_{g_i}(0)=1$, the restriction of $\Phi_{\mathbf g}$ to $t_i=0$ is independent of $g_i$. The set $\mathcal L_i(\widehat{\mathbf g})$ of labels
on this face is therefore fixed, and has at most $(R+1)^{m-1}$ elements, the number of grid vertices on the face.

If $\mathbf g\in A_i$, some $U\in\mathcal L_i(\widehat{\mathbf g})$ also labels a vertex $t$ with $t_i=R$. Then $\Phi_{\mathbf g}(t)\in U\cap B_R^m$ and its $i$-th coordinate is $\gamma_{g_i}(R)=g_i$. Thus, 
$$
 \{g_i\in B_R:\mathbf g\in A_i\}
 \subseteq\bigcup_{U\in\mathcal L_i(\widehat{\mathbf g})}\pi_i(U\cap B_R^m),
$$
where $\pi_i:G^m\to G$ is the $i$-th projection, Each projection has at most $M_R$ elements, giving at most
$(R+1)^{m-1}M_R$ choices for $g_i$. Since $\widehat{\mathbf g}$ has
$v(R)^{m-1}$ possible values. Therefore,
$$|A_i|\le v(R)^{m-1}(R+1)^{m-1}M_R.$$
The sets $A_i$ may overlap, so we have
$$
v(R)^m=\left|\bigcup_{i=1}^m A_i\right|\leq\sum_{i=1}^m |A_i| \leq m\,v(R)^{m-1}(R+1)^{m-1}M_R.
$$
Hence, $v(R)\le mC(R+1)^{m-1+D}$, contradicting the superpolynomial growth of $G$ \cite{grig}. This finisehes the proof. 
\end{proof}

\vspace{1cm}

\noindent Jintao Deng\\
\noindent Department of mathematics, Center for Operator Algebra and Noncommutative Geometry, Shanghai University of Finance and Economics\\
\noindent Email: \url{jintaodeng@sufe.edu.cn}
  
\vspace{1cm}

\noindent Geng Tian\\
\noindent Department of Mathematics, Liaoning University, Liaoning, China 110036\\
\noindent Email: \url{gengtian.ncg@gmail.com}


\begin{thebibliography}{BGS03}
\raggedright

\bibitem[BGS03]{branch}
L.~Bartholdi, R.~I.~Grigorchuk and Z.~\v{S}uni\'c, Branch groups,
in \emph{Handbook of Algebra}, vol.~3,
North-Holland, Amsterdam, 2003, 989--1112.

\bibitem[BS08]{bs}
S.~Buyalo and V.~Schroeder,
Hyperbolic dimension of metric spaces,
\emph{St. Petersburg Math. J.} \textbf{19} (2008), no.~1, 67--76.

\bibitem[Cap14]{cappadocia}
C.~Cappadocia, Large Scale Dimension Theory of Metric Spaces,
Ph.D. thesis, McMaster University, Hamilton, Ontario, 2014.

\bibitem[Cha20]{chatterjee}
S.~Chatterjee, loops in Ising lattice gauge theory,
\emph{Comm. Math. Phys.} \textbf{377} (2020), no.~1, 307--340.

\bibitem[CZ15]{cz}
X.~Chen and J.~Zhang, Large scale properties for bounded automata groups,
\emph{J. Funct. Anal.} \textbf{269} (2015), no.~2, 438--458.

\bibitem[Eng78]{engelking}
R.~Engelking, Dimension Theory,
North-Holland Mathematical Library, vol.~19,
North-Holland, Amsterdam, 1978.

\bibitem[Gri80]{burnside}
R.~I.~Grigorchuk, Burnside's problem on periodic groups,
\emph{Funktsional. Anal. i Prilozhen.} \textbf{14} (1980), no.~1, 53--54.
English translation in \emph{Funct. Anal. Appl.}
\textbf{14} (1980), no.~1, 41--43.

\bibitem[Gri85]{grig}
R.~I.~Grigorchuk,Degrees of growth of finitely generated groups, and the theory of invariant means,
\emph{Math. USSR-Izv.} \textbf{25} (1985), no.~2, 259--300
(Russian original, 1984).

\bibitem[GTY10]{gty10}
E.~Guentner, R.~Tessera and G.~Yu, A notion of geometric complexity and its application to topological rigidity,
arXiv:1008.0884v1, 2010.

\bibitem[GTY12]{gty12}
E.~Guentner, R.~Tessera and G.~Yu,
A notion of geometric complexity and its application to topological rigidity,
\emph{Invent. Math.} \textbf{189} (2012), no.~2, 315--357.

\bibitem[GTY13]{gty}
E.~Guentner, R.~Tessera and G.~Yu, Discrete groups with finite decomposition complexity,
\emph{Groups Geom. Dyn.} \textbf{7} (2013), no.~2, 377--402.

\bibitem[Hat02]{hatcher}
A.~Hatcher, Algebraic Topology,
 Cambridge University Press, Cambridge, 2002.

\bibitem[Lus99]{luscher}
M.~L\"uscher, Topology and the axial anomaly in abelian lattice gauge theories,
\emph{Nuclear Phys. B} \textbf{538} (1999), 515--529.

\bibitem[NR18]{nr}
A.~Nicas and D.~Rosenthal,
Hyperbolic dimension and decomposition complexity,
in \emph{Topological Methods in Group Theory},
London Math. Soc. Lecture Note Ser., vol.~451,
Cambridge University Press, Cambridge, 2018, 146--167.

\bibitem[NY12]{ny}
P.~W.~Nowak and G.~Yu, Large Scale Geometry,
EMS Textbooks in Mathematics,
European Mathematical Society, Z\"urich, 2012.

\bibitem[Smi07]{smith}
J.~Smith, The asymptotic dimension of the first Grigorchuk group is infinity,
\emph{Rev. Mat. Complut.} \textbf{20} (2007), no.~1, 119--121.

\bibitem[Yu19]{yu19}
G.~Yu, The Novikov conjecture,
\emph{Russian Math. Surveys} \textbf{74} (2019), no.~3, 525--541.

\end{thebibliography}
\end{document}